\documentclass[11pt,reqno]{amsart}

\usepackage[a4paper,margin=30mm]{geometry}
\usepackage[T1]{fontenc}
\usepackage{lmodern}
\usepackage{microtype}

\usepackage{amsmath,amssymb,mathtools}
\usepackage{graphicx}
\graphicspath{{figures/}{Article Template/}}
\usepackage{booktabs}

\usepackage[hidelinks]{hyperref}

\theoremstyle{plain}
\newtheorem{theorem}{Theorem}
\newtheorem{proposition}{Proposition}

\theoremstyle{definition}

\newtheorem{example}{Example}

\theoremstyle{remark}
\newtheorem*{remark}{Remark}

\allowdisplaybreaks

\title[The Bottleneck Distance]{The Bottleneck Distance: Clarifications, Examples, and Limitations}

\author{Chuan-Shen Hu}
\address{Department of Applied Mathematics, National University of Kaohsiung, Kaohsiung, Taiwan}

\date{} 
\subjclass[2020]{55N31, 62R40, 68U10}
\keywords{Topological data analysis, persistent homology, persistence diagrams, bottleneck distance, digital image analysis}
\hypersetup{
    pdftitle={The Bottleneck Distance: Clarifications, Examples, and Limitations},
    pdfauthor={Chuan-Shen Hu},
    pdfsubject={Topological data analysis},
    pdfkeywords={persistent homology, persistence diagrams, bottleneck distance}
}

\begin{document}

\begin{abstract}
The bottleneck distance is one of the most widely used metrics for comparing persistence diagrams in topological data analysis. Beginning with a motivating discussion of how persistence diagrams arise from data and why they should be compared, this expository note provides both a conceptual introduction to and a detailed mathematical discussion of the bottleneck distance for readers with a basic background in mathematical analysis. By representing persistence diagrams as sets rather than multisets, we present a matching-based formulation that clarifies several technical aspects of the definition and leads to accessible proofs of its basic pseudometric properties. We also give an elementary discussion of the completeness behavior of the bottleneck distance on finite persistence diagrams and illustrate several limitations through explicit examples motivated in part by digital image analysis. Our aim is to provide an accessible entry point to the metric geometry of persistence diagrams and its applications to topological data analysis.
\end{abstract}

\maketitle

\section{Introduction} 
\emph{Persistence diagrams} (or \emph{persistence barcodes} \cite{carlsson2005PersistenceShape,ghrist2008barcodes}) are among the central objects in topological data analysis (TDA), providing a compact summary of how topological features of data evolve across multiple scales \cite{cohen2005stability,Structure_Stability_Persistence_Module}. Roughly speaking, a persistence diagram records when geometric features such as connected components, loops, and holes appear and disappear during a filtration. As persistence diagrams are frequently computed from noisy or perturbed data, a natural mathematical question is how to measure the difference between two such summaries. One of the most widely used choices is the \emph{bottleneck distance}, which measures the largest discrepancy between matched topological features in two diagrams.

Although the bottleneck distance admits a clear geometric intuition, variations in mathematical settings, definitions, and conventions can make its properties difficult for beginners to formulate and verify. For example, when multiplicities are not made explicit, the multiset representation of persistence diagrams and its role in the bottleneck distance may be confusing to readers unfamiliar with multisets. Moreover, comparing persistence diagrams of different cardinalities often requires adjoining additional points on the diagonal and constructing bijections between the resulting extended diagrams, which can further obscure the definition. Finally, certain formulations of the bottleneck distance do not align naturally with the conventional notion of the infimum for subsets of the real number system; see \eqref{Eq. Original definition of bottleneck distance}. These ideas make the bottleneck distance an instructive example of how elementary real analysis appears in a modern topic of applied mathematics.

Beginning with an intuitive discussion of persistence diagrams and their role in comparing data, this self-contained exposition gradually develops the mathematical theory of the bottleneck distance through detailed proofs using only basic set theory, the completeness of the real number system, and standard notions of metric spaces and sequences (see, e.g., the first few chapters of \cite{Rudin}). By adopting a formulation tailored to this exposition, concepts that are often sources of confusion for beginners, such as multisets, bijections between persistence diagrams of different cardinalities, and the associated notion of cost, are presented in a transparent and elementary manner. Along the way, we discuss finite persistence diagrams, including an elementary treatment of completeness, and illustrate some limitations through examples motivated in part by digital image analysis. Accordingly, this exposition is intended to provide undergraduate readers with a natural bridge between foundational mathematical analysis and contemporary research in topological data analysis.

\section{Persistence diagrams as topological summaries}

\begin{figure}
    \centering
    \includegraphics[width=0.75\linewidth]{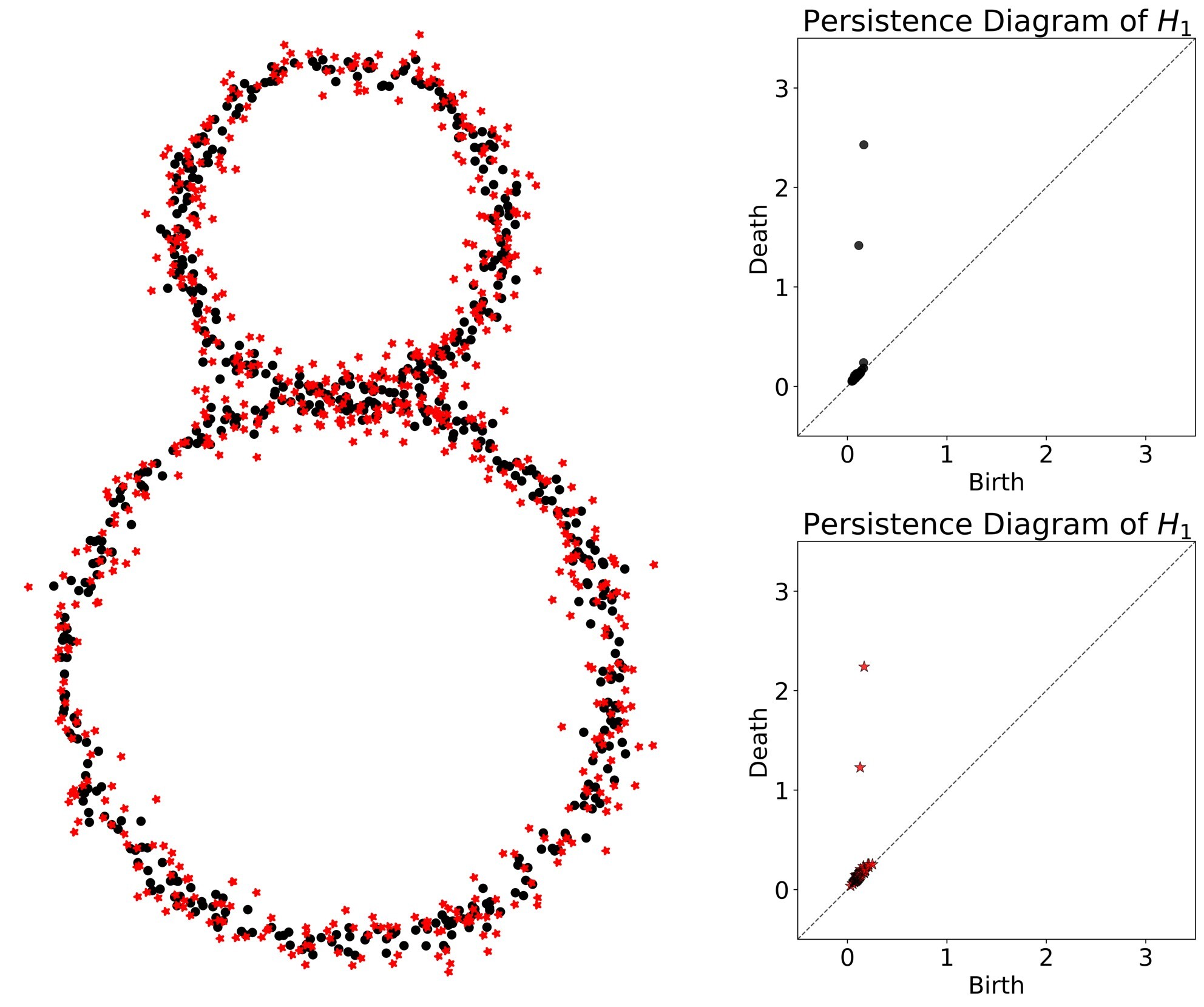}
    \caption{Two two-dimensional point clouds sampled from a figure-eight shape (left) and their corresponding persistence diagrams capturing the intrinsic loop structures of the underlying shape (right).}
    \label{fig:point cloud and PD}
\end{figure}

Topological data analysis (TDA) is based on the viewpoint that data possess underlying geometric and topological structures. One of the major aims of TDA is to extract intrinsic topological structures from data, which are then summarized by topological descriptors such as \emph{persistence diagrams}. A common type of data studied in TDA is a \emph{point cloud}, namely, a finite collection of points in a metric space, such as a Euclidean space. Such point clouds may arise either by sampling an underlying geometric object or by representing high-dimensional data as feature vectors. In many applications, these points exhibit an underlying geometric or topological structure, such as a low-dimensional geometric object embedded in a high-dimensional ambient space.

Figure~\ref{fig:point cloud and PD} shows two point clouds sampled from a figure ``8'' together with their corresponding persistence diagrams, called the \emph{first persistence diagrams} (or the \emph{persistence diagrams} of $H_1$) in a standard topological data analysis framework \cite{hausmann1995vietoris}. Although each point cloud consists of only finitely many points, both clearly reveal the two intrinsic loop structures of the sampled shape. By analyzing the data across multiple spatial scales, TDA detects these topological features and summarizes them in persistence diagrams, where each topological feature is represented by a point above the diagonal line. Points farther from the diagonal typically correspond to more prominent or significant topological features. In Figure~\ref{fig:point cloud and PD}, the two prominent points represent the two intrinsic loops (or \emph{one-dimensional holes}) of the underlying figure-eight shape. In this example, the larger loop is represented by a point farther from the diagonal than the smaller loop. By contrast, points near the diagonal are generally regarded as representing noise or insignificant topological features.

\begin{figure}
    \centering
    \includegraphics[width=0.46\linewidth]{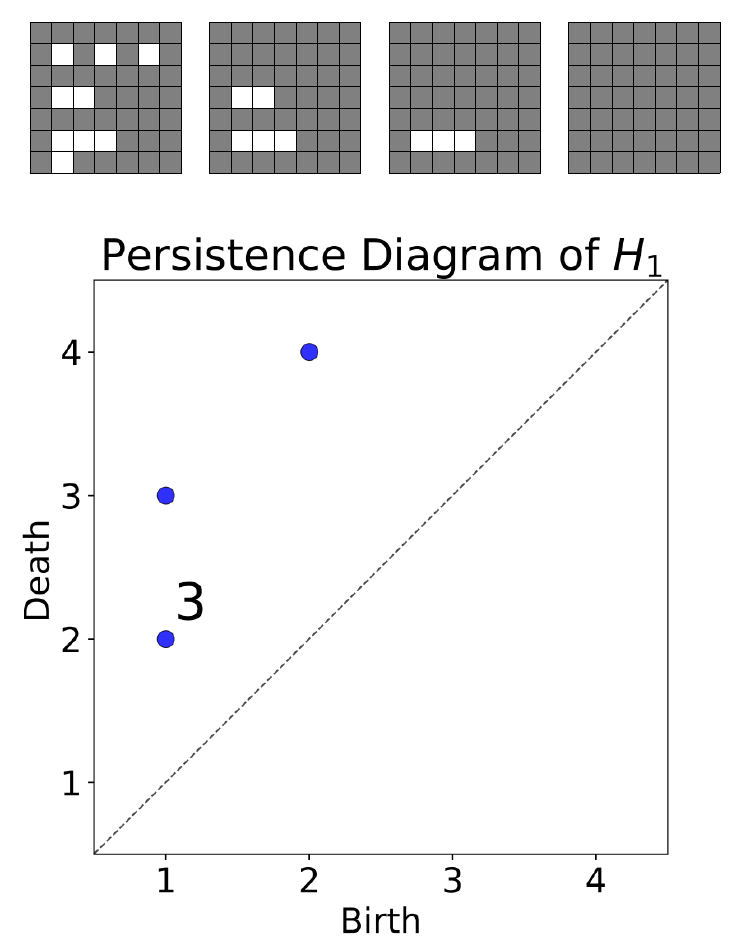}
    \caption{A filtration consisting of four $7\times7$ binary images (top) and the corresponding first persistence diagram (bottom). Each gray block represents a black pixel. Numbers are displayed only for points of multiplicity greater than $1$.}
    \label{fig:image filtration and 1st PD}
\end{figure}

Although point clouds are among the most common data types in topological data analysis, persistence diagrams can also be computed from digital images, which will serve as the primary examples in this exposition. For point clouds, persistence diagrams are typically obtained from metric-based filtrations built on the underlying Euclidean or metric structure. By contrast, digital images admit a wider variety of filtration constructions based on image intensities, thresholding, image processing, and other combinatorial or discrete operations. Formally, a \emph{(finite) filtration} is a nested sequence
\begin{equation*}
\emptyset \subseteq X_1 \subseteq X_2 \subseteq \cdots \subseteq X_n
\end{equation*}
of topological spaces. In digital image analysis, each $X_i$ is represented as a subspace of $\mathbb{R}^2$ obtained by taking the union of the closed unit squares corresponding to the black pixels of a binary image. Figure~\ref{fig:image filtration and 1st PD} shows a filtration of four binary images. Starting from the original image, the subsequent images are obtained by removing horizontal white segments of lengths at most $1$, $2$, and $3$, respectively. Consequently, the increasing black pixel regions induce a filtration of subspaces of $\mathbb{R}^2$.

Moreover, persistence diagrams computed from digital images often provide more direct geometric interpretations of the underlying image structures. Specifically, for the filtration shown in Figure~\ref{fig:image filtration and 1st PD}, the corresponding first persistence diagram records how loops (i.e., holes) enclosed by black pixels appear, persist across successive stages, and eventually disappear. This evolution is summarized by assigning to each loop structure a pair $(b,d)$, called a \emph{persistence interval}, where the \emph{birth} value $b$ denotes the stage at which the feature first appears and the \emph{death} value $d$ denotes the stage at which it disappears. Consequently, the persistence interval $(b,d)$ records the lifetime of the corresponding topological feature throughout the filtration. In this example, the corresponding persistence diagram is represented by the multiset
\begin{equation}\label{Eq. Multiset representation}
\mathcal{P} = \{(1,2),(1,2),(1,2),(1,3),(2,4)\}.
\end{equation}
Here, the three copies of $(1,2)$ correspond to three holes that appear in the first image and disappear in the second image. The interval $(1,3)$ represents a hole that appears in the first image and disappears in the third image, while $(2,4)$ corresponds to a hole that appears in the second image and disappears in the fourth (final) image.

\begin{figure}
    \centering
    \includegraphics[width=0.7\linewidth]{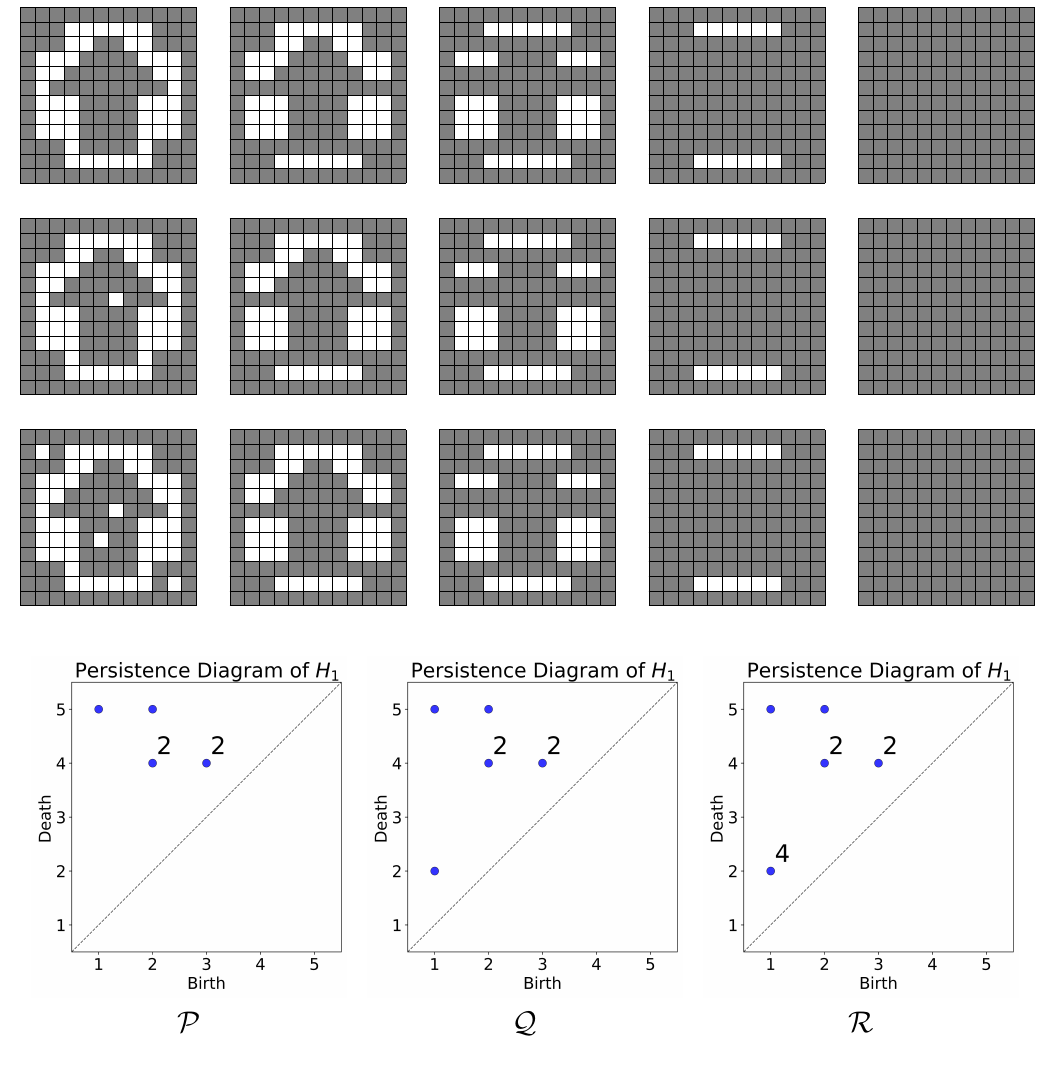}
    \caption{Filtrations of binary images and the induced first persistence diagrams, which record the birth--death pairs of hole structures in the filtrations.}
    \label{fig:filtrations_and_pds}
\end{figure}

\section{Comparing persistence diagrams}

In topological data analysis, comparing persistence diagrams is essential. As illustrated in Figures~\ref{fig:point cloud and PD} and \ref{fig:filtrations_and_pds}, small perturbations of point clouds or modifications of digital images may produce different persistence diagrams, making it a fundamental problem to quantify the differences between them. One of the most widely used measures is the \emph{bottleneck distance}. Although the bottleneck distance is geometrically intuitive and relatively easy to compute, the mathematical settings and formulations adopted in the literature vary considerably, making its underlying ideas difficult for beginners to grasp. The remainder of this article therefore develops the bottleneck distance from first principles through a self-contained, detailed, and bottom-up exposition using only standard topics from undergraduate mathematical analysis.

\section{Bottleneck distance}

In this section we develop the bottleneck distance from first principles. We begin by introducing the necessary mathematical settings and a formal representation of persistence diagrams. We then reformulate persistence diagrams as sets, allowing matchings to be defined in an elementary manner. Finally, this framework leads naturally to the definition of the bottleneck distance used throughout this exposition.

\subsection{Mathematical settings}
Throughout this exposition, we use standard notation for number systems. The symbols $\mathbb{Z}$, $\mathbb{N}$, $\mathbb{Q}$, and $\mathbb{R}$ denote the sets of integers, positive integers, rational numbers, and real numbers, respectively, and we set $\mathbb{N}_0=\mathbb{N}\cup\{0\}$. Let $\Delta=\{(x,x)\in\mathbb{R}^2\mid x\in\mathbb{R}\}$ be the diagonal, and define $\Delta^{+}=\{(x,y)\in\mathbb{R}^2\mid x<y\}$. Furthermore, to define the bottleneck distance, we work in the extended real line $\overline{\mathbb{R}}=\mathbb{R}\cup\{-\infty,+\infty\}$, where every subset has a well-defined supremum and infimum. We also write $[0,+\infty]=\{x\in\overline{\mathbb{R}}\mid x\geq 0\}$. In particular, $\sup(\emptyset)=-\infty$ and $\inf(\emptyset)=+\infty$ by the definitions of supremum and infimum.

\subsection{Persistence diagrams}
In computational topology, a \emph{persistence diagram} (PD) can be viewed as a multiset on $\Delta^{+}$, or equivalently, as a function $\mathcal{P}:\Delta^{+}\to\mathbb{N}_0$. Each $I=(a,b)\in\Delta^{+}$ is a \emph{persistence interval} (or simply an \emph{interval}) with \emph{birth} $a$ and \emph{death} $b$ ($a<b$). The interval $I$ appears in $\mathcal{P}$ if and only if $\mathcal{P}(I)>0$, with $\mathcal{P}(I)$ giving its \emph{multiplicity}. Equation~\eqref{Eq. Multiset representation} provides a typical example of this multiset representation. In particular,
\begin{equation*}
\mathcal{P}((1,2)) = 3, \quad \mathcal{P}((1,3)) = 1, \quad \text{and} \quad \mathcal{P}((2,4)) = 1.    
\end{equation*}

Under this representation, standard set relations and operations (e.g., membership, inclusion, intersection, and union) extend \cite{singh2007overview}, and the empty set $\emptyset$ is also regarded as a PD. Furthermore, to avoid arithmetic conventions involving $\pm\infty$ (e.g., $\infty-\infty$), we restrict attention to PDs whose intervals have finite birth and death values. This restriction is natural in applications, since intervals with infinite endpoints are usually omitted in practice.
 
\subsection{Persistence diagrams as sets}

Although multisets provide a natural representation of PDs, they may lead to notational ambiguities when defining functions between diagrams. For example, if a PD contains multiple copies of the interval $(1,2)$, then a function sending $(1,2)$ to another interval does not specify which copy of $(1,2)$ is the input. In this exposition, we adopt a standard alternative representation in which a multiset $\mathcal{P}$ over $\Delta^{+}$ is identified with the set of pairs $(I,k)$, where $I \in \Delta^{+}$, $\mathcal{P}(I) > 0$, and $k \in \{1,2,\ldots,\mathcal{P}(I)\}$. Each such pair $(I,k)$ is simply denoted by $\mathbf{I}$. Under this representation, a PD can be viewed as a subset of $\Delta^{+} \times \mathbb{N}$.

\subsection{Costs of persistence intervals}
To measure the difference between two PDs $\mathcal{P}$ and $\mathcal{Q}$ at a global level, one is naturally led to the notion of a \emph{matching} between the two diagrams (defined in the next subsection), which aggregates the discrepancies between matched and unmatched persistence intervals. The bottleneck distance is therefore built upon the notion of cost assigned to a persistence interval or a pair of persistence intervals. In particular, each persistence interval $\mathbf{I} = (I,k)$ with $I = (a,b)$ is associated with a \emph{cost} value defined by
\begin{equation*}
\operatorname{cost}(\mathbf{I}) = \frac{b-a}{2},
\end{equation*}
which corresponds to the $\ell_{\infty}$ distance between the point $I = (a,b)$ and its orthogonal projection $\pi(I) = \bigl(\tfrac{a+b}{2}, \tfrac{a+b}{2}\bigr)$ onto the diagonal $\Delta$. In particular, $\|I-\pi(I)\|_{\infty}$ is the minimum of $\|I-J\|_{\infty}$ over all $J\in\Delta$. On the other hand, for arbitrary PDs $\mathcal{P}$ and $\mathcal{Q}$ over $\Delta^{+}$, and for a pair $(\mathbf{I},\mathbf{J})\in\mathcal{P}\times\mathcal{Q}$ of persistence intervals, where $\mathbf{I}=(I,k)$ and $\mathbf{J}=(J,l)$, the associated matching cost is defined as
\begin{equation*}
\operatorname{cost}(\mathbf{I},\mathbf{J}) = \Vert I - J \Vert_\infty.   
\end{equation*}
Intuitively, the cost associated with a pair $(\mathbf{I},\mathbf{J})$ quantifies the local discrepancy between the PDs $\mathcal{P}$ and $\mathcal{Q}$. On the other hand, the cost of a single interval $\mathbf{I}=(I,k)\in\mathcal{P}\sqcup\mathcal{Q}$ can be interpreted as the $\ell_{\infty}$ distance between $I$ and its projection $\pi(I)$ onto the diagonal.

\begin{figure}
    \centering
    \includegraphics[width=\linewidth]{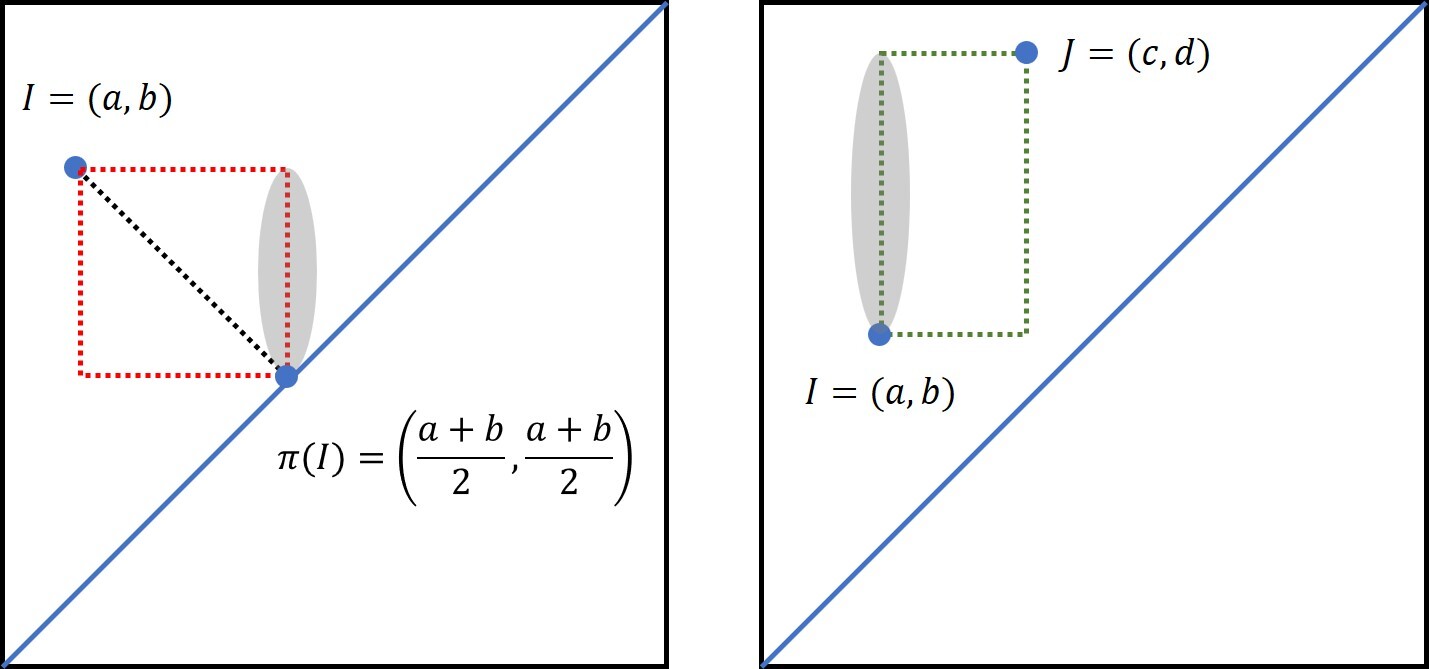}
    \caption{Geometric interpretations in $\mathbb{R}^2$ of the costs of a single persistence interval and a pair of persistence intervals.}
    \label{fig: costs}
\end{figure}

Figure~\ref{fig: costs} illustrates the geometric interpretations of the costs of persistence intervals in the plane $\mathbb{R}^2$. Let $\mathbf{I}=(I,k)$ and $\mathbf{J}=(J,l)$, where $I=(a,b)$ and $J=(c,d)$. As shown in Figure~\ref{fig: costs}(a), the $\operatorname{cost}(\mathbf{I})$ is equal to the side length of the dashed square. Similarly, Figure~\ref{fig: costs}(b) shows that $\operatorname{cost}(\mathbf{I},\mathbf{J})$ is equal to the length of the longer side of the dashed rectangle.

\subsection{Matchings and bottleneck distance}

\begin{figure}
    \centering
    \includegraphics[width=\linewidth]{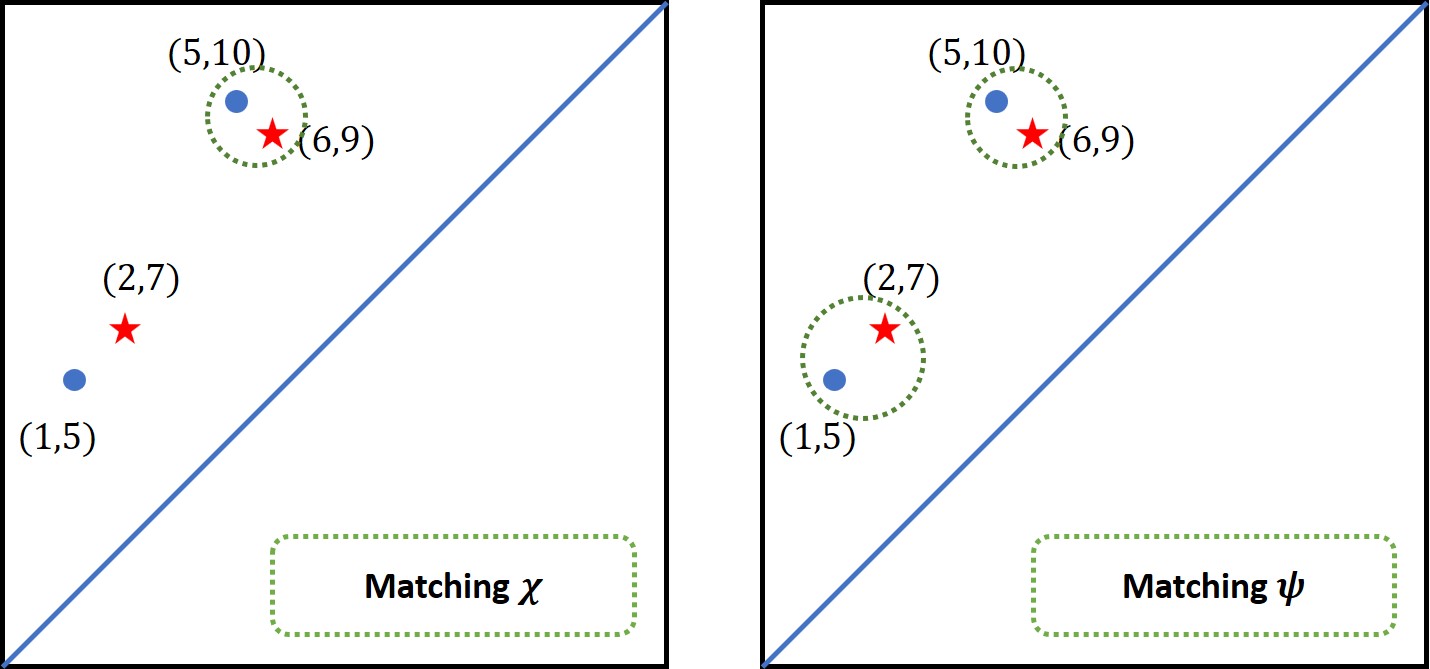}
    \caption{Two matchings, $\chi$ (left) and $\psi$ (right), between the persistence diagrams $\mathcal{P}$ and $\mathcal{Q}$. Dots represent persistence intervals in $\mathcal{P}$, stars represent persistence intervals in $\mathcal{Q}$, and dashed circles indicate matched pairs.}
    \label{fig:matchings}
\end{figure}

Given two PDs $\mathcal{P}$ and $\mathcal{Q}$ viewed as subsets of $\Delta^{+} \times \mathbb{N}$, a \emph{matching} between $\mathcal{P}$ and $\mathcal{Q}$ is a bijection $\chi \colon \mathcal{A} \to \mathcal{B}$, where $\mathcal{A} \subseteq \mathcal{P}$ and $\mathcal{B} \subseteq \mathcal{Q}$. We denote by $\mathbb{M}(\mathcal{P}, \mathcal{Q})$ the set of all matchings between $\mathcal{P}$ and $\mathcal{Q}$. The set $\mathbb{M}(\mathcal{P}, \mathcal{Q})$ is always nonempty, since the empty matching $\emptyset : \emptyset \to \emptyset$ between $\mathcal{P}$ and $\mathcal{Q}$ always exists. Furthermore, $\mathbb{M}(\mathcal{P}, \mathcal{Q}) = \{ \emptyset \}$ if and only if $\mathcal{P}=\emptyset$ or $\mathcal{Q}=\emptyset$. Given a matching $\chi \in \mathbb{M}(\mathcal{P}, \mathcal{Q})$, a pair $(\mathbf{I}, \mathbf{J}) \in \mathcal{P} \times \mathcal{Q}$ is called a \emph{matched pair} if $(\mathbf{I}, \mathbf{J}) \in \chi$, i.e., $\chi(\mathbf{I}) = \mathbf{J}$. An element $\mathbf{I}$ in $\mathcal{P}$ or $\mathcal{Q}$ is called \emph{unmatched} if it does not appear in any matched pair. Then, the \emph{bottleneck distance} between $\mathcal{P}$ and $\mathcal{Q}$ is defined as
\begin{equation}\label{Eq. Definition of bottleneck distance}
d_B(\mathcal{P}, \mathcal{Q}) = \inf_{\chi \in \mathbb{M}(\mathcal{P}, \mathcal{Q})} \max \left\{ \sup_{(\mathbf{I},\mathbf{J}) \in \chi} \mathrm{cost}(\mathbf{I},\mathbf{J}), \sup_{\text{unmatched}~ \mathbf{I} \in \mathcal{P} \sqcup \mathcal{Q}} \mathrm{cost}(\mathbf{I}), 0 \right\}. 
\end{equation}
For simplicity, for any matching $\chi\in\mathbb{M}(\mathcal{P},\mathcal{Q})$, we define its \emph{cost} by 
\begin{equation*}
\operatorname{cost}(\chi) = \max \left\{ \sup_{(\mathbf{I},\mathbf{J}) \in \chi} \mathrm{cost}(\mathbf{I},\mathbf{J}), \sup_{\text{unmatched}~ \mathbf{I} \in \mathcal{P} \sqcup \mathcal{Q}} \mathrm{cost}(\mathbf{I}), 0 \right\}.    
\end{equation*}
In particular, when $\chi=\emptyset$, we have
\begin{equation*}
\operatorname{cost}(\chi) = \max \left\{ -\infty, \sup_{\text{unmatched}~ \mathbf{I} \in \mathcal{P} \sqcup \mathcal{Q}} \mathrm{cost}(\mathbf{I}), 0 \right\}.    
\end{equation*}
Moreover, when $\mathcal{P}=\emptyset$ and $\mathcal{Q}\neq\emptyset$ (resp. $\mathcal{P}\neq\emptyset$ and $\mathcal{Q}=\emptyset$), we have  
\begin{equation*}
d_B(\mathcal{P}, \mathcal{Q}) = \sup_{\mathbf{I} \in \mathcal{Q}}~\mathrm{cost}(\mathbf{I}) \quad \left(\text{resp.}~ d_B(\mathcal{P}, \mathcal{Q}) = \sup_{\mathbf{I} \in \mathcal{P}}~\mathrm{cost}(\mathbf{I}) \right).   
\end{equation*}
We emphasize that the definition of the bottleneck distance in \eqref{Eq. Definition of bottleneck distance}, formulated via matchings between PDs, is slightly different from the original definition in \eqref{Eq. Original definition of bottleneck distance} below (see, for example, \cite{oudot2015persistence}). 
\begin{equation}\label{Eq. Original definition of bottleneck distance}
d_B'(\mathcal{P}, \mathcal{Q}) = \inf_{\chi \in \mathbb{M}(\mathcal{P}, \mathcal{Q})} \max \left\{ \sup_{(\mathbf{I},\mathbf{J}) \in \chi} \mathrm{cost}(\mathbf{I},\mathbf{J}), \sup_{\text{unmatched}~ \mathbf{I} \in \mathcal{P} \sqcup \mathcal{Q}} \mathrm{cost}(\mathbf{I}) \right\}. 
\end{equation}
The main difference between \eqref{Eq. Definition of bottleneck distance} and \eqref{Eq. Original definition of bottleneck distance} lies in how the empty PD is handled. In particular, \eqref{Eq. Definition of bottleneck distance} guarantees that the bottleneck distance between any two PDs is nonnegative, even when the empty set is regarded as a PD. Specifically, when $\mathcal{P}=\mathcal{Q}=\emptyset$, the matching set $\mathbb{M}(\mathcal{P},\mathcal{Q})$ consists of a single element, namely the empty matching $\chi=\emptyset$, and one has
\begin{equation*}
\sup_{(\mathbf{I},\mathbf{J}) \in \chi} \mathrm{cost}(\mathbf{I},\mathbf{J}) = -\infty = \sup_{\text{unmatched}~ \mathbf{I} \in \mathcal{P} \sqcup \mathcal{Q}} \mathrm{cost}(\mathbf{I}).    
\end{equation*}
Consequently, the resulting distance satisfies $d_B'(\emptyset,\emptyset) = -\infty$, which is not a meaningful distance value. In contrast, under the definition given in \eqref{Eq. Definition of bottleneck distance}, we obtain that the distance $d_B(\emptyset,\emptyset)$ is zero, as expected for a distance function.

Figure~\ref{fig:matchings} illustrates two matchings between the PDs
\begin{equation*}
\mathcal{P}=\{(1,5),(5,10)\}
\quad\text{and}\quad
\mathcal{Q}=\{(2,7),(6,9)\},    
\end{equation*}
where every interval has multiplicity one. The left figure shows the matching
\begin{equation*}
\chi=\{((5,10),(6,9))\},    
\end{equation*}
under which the intervals $(1,5)\in\mathcal{P}$ and $(2,7)\in\mathcal{Q}$ are unmatched. The right figure shows the matching
\begin{equation*}
\psi=\{((1,5),(2,7)),((5,10),(6,9))\},    
\end{equation*}
under which every persistence interval is matched. For the matching $\chi$, we have
\begin{equation*}
\operatorname{cost}(\chi)
=
\max\left\{
1,\,
2,\,
\frac{7-2}{2},\,
0
\right\}
=
\frac52.   
\end{equation*}
On the other hand, for the matching $\psi$, we have
\begin{equation*}
\operatorname{cost}(\psi) = \max\{2,1,0\} = 2.    
\end{equation*}
Since $\operatorname{cost}(\psi)<\operatorname{cost}(\chi)$, the matching $\psi$ provides a better correspondence between the two PDs. In fact,
\begin{equation*}
d_B(\mathcal{P},\mathcal{Q})=2,    
\end{equation*}
since no matching can have cost smaller than $2$. Thus, the bottleneck distance is obtained by minimizing the largest local discrepancy over all possible matchings.

\begin{remark}
It is worth noting that some definitions regard the entire diagonal $\Delta$ as the set of \emph{trivial persistence intervals} contained in every PD (see, for example, \cite{SchniderWeberTDA24}). Under this convention, every PD is uncountable, and the bottleneck distance is defined via bijections between diagrams. Although mathematically equivalent, this formulation requires handling bijections between uncountable sets, which is less convenient for exposition and practical computation. We therefore adopt the equivalent matching-based formulation from the literature (e.g., \cite{oudot2015persistence}).    
\end{remark}

\section{Properties of bottleneck distance}

In this section we investigate the fundamental properties of the bottleneck distance. We begin by establishing its basic metric properties on the collection of all PDs. We then explain why the bottleneck distance is not, in general, a metric, and conclude by considering the important special case of finite PDs, where it indeed defines a metric.

\subsection{The bottleneck distance as a pseudometric}
We first examine the pseudometric properties of the bottleneck distance under the mathematical framework established in the preceding sections. Specifically, let $\mathfrak{D}$ denote the collection of all PDs. It is well known that the bottleneck distance $d_B:\mathfrak{D}\times\mathfrak{D}\to\overline{\mathbb{R}}$ defines a extended pseudometric on $\mathfrak{D}$. That is, for any $\mathcal{P},\mathcal{Q},\mathcal{R}\in\mathfrak{D}$, one has (a) $d_B(\mathcal{P},\mathcal{P})=0$; (b) $d_B(\mathcal{P},\mathcal{Q})=d_B(\mathcal{Q},\mathcal{P})$; and (c) $d_B(\mathcal{P},\mathcal{R})\leq d_B(\mathcal{P},\mathcal{Q})+d_B(\mathcal{Q},\mathcal{R})$. To maintain the self-contained nature of this expository paper on the bottleneck distance, we present proofs of these three properties.

For property (a), observe that the identity map $\operatorname{id}_{\mathcal{P}}:\mathcal{P}\to\mathcal{P}$ is a matching from $\mathcal{P}$ to itself, pairing each interval $\mathbf{I} \in \mathcal{P}$ with $(\mathbf{I}, \mathbf{I})$, which has zero cost. When $\mathcal{P} = \emptyset$, $d_B(\mathcal{P}, \mathcal{P}) = \operatorname{cost}(\emptyset) = 0$. Consequently, assertion (a) follows. On the other hand, for any PDs $\mathcal{P}$ and $\mathcal{Q}$, each matching $\chi\in\mathbb{M}(\mathcal{P},\mathcal{Q})$ induces a matching $\omega\in\mathbb{M}(\mathcal{Q},\mathcal{P})$ by swapping pairs, i.e., $(\mathbf{I},\mathbf{J})\in\chi$ if and only if $(\mathbf{J},\mathbf{I})\in\omega$. Since $\mathrm{cost}(\mathbf{I},\mathbf{J})=\mathrm{cost}(\mathbf{J},\mathbf{I})$ for all $(\mathbf{I},\mathbf{J})\in\chi$, assertion (b) follows.

We now turn to the proof of property (c). Let $\mathcal{P}$ and $\mathcal{R}$ be PDs. If $\mathcal{P}=\emptyset$ and $\mathcal{R}=\emptyset$, then $d_B(\mathcal{P},\mathcal{R})=0$, and hence the inequality $d_B(\mathcal{P},\mathcal{R})\leq d_B(\mathcal{P},\mathcal{Q})+d_B(\mathcal{Q},\mathcal{R})$ holds for every PD $\mathcal{Q}$. Without loss of generality, we may assume that $\mathcal{P}$ is nonempty. Let $\chi\in\mathbb{M}(\mathcal{P},\mathcal{Q})$ and $\omega\in\mathbb{M}(\mathcal{Q},\mathcal{R})$ be matchings. Define the \emph{composition matching} $\omega\circ\chi\in\mathbb{M}(\mathcal{P},\mathcal{R})$ by collecting all pairs $(\mathbf{I},\mathbf{K})\in\mathcal{P}\times\mathcal{R}$ for which there exists $\mathbf{J}\in\mathcal{Q}$ such that $(\mathbf{I},\mathbf{J})\in\chi$ and $(\mathbf{J},\mathbf{K})\in\omega$. Then the following three cases arise and are discussed below.

Case 1: If $(\mathbf{I},\mathbf{J})\in\chi$ and $(\mathbf{J},\mathbf{K})\in\omega$ for some $\mathbf{J}\in\mathcal{Q}$, then
\begin{equation*}
\begin{split}
\operatorname{cost}(\mathbf{I},\mathbf{K}) &= \Vert I - K \Vert_\infty \leq \Vert I - J \Vert_\infty + \Vert J - K \Vert_\infty \\
&= \operatorname{cost}(\mathbf{I},\mathbf{J}) + \operatorname{cost}(\mathbf{J},\mathbf{K}) \leq \operatorname{cost}(\chi) + \operatorname{cost}(\omega).    
\end{split}    
\end{equation*}

Case 2: If $\mathbf{I}\in\mathcal{P}$ is unmatched under the matching $\omega \circ \chi$, then either $\mathbf{I}\in\mathcal{P}$ is unmatched under the matching $\chi$ or $(\mathbf{I},\chi(\mathbf{I}))\in\chi$ while the mapped persistence interval $\chi(\mathbf{I}) = \mathbf{J} \in \mathcal{Q}$ is unmatched under the matching $\omega$. For the first case, we have
\begin{equation*}
\operatorname{cost}(\mathbf{I})\leq \operatorname{cost}(\chi).
\end{equation*}
For the second case, we have
\begin{equation*}
\begin{split}
\operatorname{cost}(\mathbf{I}) &= \Vert I - \pi(I) \Vert_\infty \leq \Vert I - \pi(J) \Vert_\infty \\
&\leq \Vert I - J \Vert_\infty + \Vert J - \pi(J) \Vert_\infty \\ 
&= \operatorname{cost}(\mathbf{I}, \mathbf{J}) + \operatorname{cost}(\mathbf{J}) \leq \operatorname{cost}(\chi) + \operatorname{cost}(\omega),
\end{split}
\end{equation*}
where the first inequality follows from the fact that $\|I-\pi(I)\|_{\infty}$ is the minimum of $\|I-K\|_{\infty}$ over all $K\in\Delta$.

Case 3: Dually, by a symmetric argument, if $\mathbf{K}\in\mathcal{R}$ is unmatched under the matching $\omega \circ \chi$, then either $\mathbf{K}\in\mathcal{R}$ is unmatched under the matching $\omega$ or there is a $\mathbf{J} \in \mathcal{Q}$ such that $\omega(\mathbf{J}) = \mathbf{K}$ while $\mathbf{J} \in \mathcal{Q}$ is unmatched under the matching $\chi$. For the first case, we have
\begin{equation*}
\operatorname{cost}(\mathbf{K})\leq \operatorname{cost}(\omega).    
\end{equation*}
For the second case, we have 
\begin{equation*}
\begin{split}
\operatorname{cost}(\mathbf{K}) &= \Vert K - \pi(K) \Vert_\infty \leq \Vert K - \pi(J) \Vert_\infty \\
&\leq \Vert K - J \Vert_\infty + \Vert J - \pi(J) \Vert_\infty \\ 
&= \operatorname{cost}(\mathbf{J}, \mathbf{K}) + \operatorname{cost}(\mathbf{J}) \leq \operatorname{cost}(\omega) + \operatorname{cost}(\chi).
\end{split}
\end{equation*}
Consequently, since $\omega \circ \chi \in \mathbb{M}(\mathcal{P}, \mathcal{R})$ 
defines a matching from $\mathcal{P}$ to $\mathcal{R}$, combining the results 
from the three cases yields the following inequalities:  
\begin{equation*}
d_B(\mathcal{P},\mathcal{R})\leq \operatorname{cost}(\omega\circ\chi)\leq \operatorname{cost}(\chi)+\operatorname{cost}(\omega).
\end{equation*}
Taking the infimum over all such $\chi$ and $\omega$ yields assertion (c), using the identity $\inf(A+B)=\inf(A)+\inf(B)$, where $A+B=\{a+b\mid a\in A,\ b\in B\}$, for subsets $A,B\subseteq[0,+\infty]$. 

\subsection{Why the bottleneck distance is not a metric}
So far, we have shown that the bottleneck distance defines an extended pseudometric on the set of all PDs. However, it is not a metric in general, since the converse of (a) may fail. As we show below, there exist distinct PDs whose bottleneck distance is zero. Building on the counterexample presented in~\cite{oudot2015persistence} (p.~51), we now refine the underlying setting in order to clarify this phenomenon and provide a detailed proof.

\begin{example}
Consider the sets $\mathcal{P}=\mathbb{Q}^2\cap\Delta^{+}$ and $\mathcal{Q}=(\mathbb{Q}+\sqrt{2})^2\cap\Delta^{+}$ as PDs in which each interval has multiplicity $1$. Then $\mathcal{P} \neq \mathcal{Q}$, yet $d_B(\mathcal{P},\mathcal{Q})=0$.  
\end{example}
\begin{proof}
It is clear that $\mathcal{P} \neq \mathcal{Q}$, since all points in $\mathcal{P}$ have rational coordinates, whereas all points in $\mathcal{Q}$ have irrational coordinates. Let $\epsilon>0$ be arbitrary with $\epsilon<\sqrt{2}$. Since $\mathbb{Q}$ is dense in $\mathbb{R}$, there exists $r\in\mathbb{Q}$ such that $r\in(\sqrt{2}-\epsilon,\sqrt{2})$. Note that every element in $\mathcal{P}$ can be uniquely represented by the form $(a+r,b+r)$ with $(a,b)\in\mathbb{Q}^2\cap\Delta^{+}$. Let $\chi:\mathcal{P}\to\mathcal{Q}$ be the bijection sending each point $(a+r,b+r)$ with $(a,b)\in\mathbb{Q}^2\cap\Delta^{+}$ to $(a+\sqrt{2},b+\sqrt{2})$. Then $\operatorname{cost}(\chi)=\sqrt{2}-r<\epsilon$. Since $\epsilon$ can be chosen arbitrarily small, we conclude that $d_B(\mathcal{P},\mathcal{Q}) = 0$.
\end{proof}

\subsection{Bottleneck distance for finite diagrams}
Persistence diagrams with finitely many intervals are ubiquitous in applications, arising naturally from finite point clouds and digital images. Moreover, restricting $d_B:\mathfrak{D}\times\mathfrak{D}\to\overline{\mathbb{R}}$ to finite PDs yields a metric. We summarize this standard fact in the following theorem and include an elementary proof showing that the bottleneck distance is not complete.

\begin{theorem}
Let $\widehat{\mathfrak{D}}\subseteq\mathfrak{D}$ denote the set of all finite PDs. Then the restriction of $d_B$ to $\widehat{\mathfrak{D}}\times\widehat{\mathfrak{D}}$ defines a metric.
\end{theorem}
\begin{proof}
It suffices to show that for any $\mathcal{P},\mathcal{Q}\in\widehat{\mathfrak{D}}$, the condition $d_B(\mathcal{P},\mathcal{Q})=0$ implies $\mathcal{P}=\mathcal{Q}$. By \eqref{Eq. Definition of bottleneck distance}, since $\mathbb{M}(\mathcal{P},\mathcal{Q})$ is finite, there exists a $\chi\in\mathbb{M}(\mathcal{P},\mathcal{Q})$ such that $\operatorname{cost} (\chi)=d_B(\mathcal{P},\mathcal{Q})=0$. This implies that no element of $\mathcal{P}\sqcup\mathcal{Q}$ can be unmatched, since $\operatorname{cost}(\mathbf{I})>0$ for any persistence interval $\mathbf{I}$ in a PD.  In particular, $\chi$ is a bijection, and thus $\mathcal{P}$ and $\mathcal{Q}$ have the same cardinality.  Furthermore, we have $\operatorname{cost}(\mathbf{I},\chi(\mathbf{I}))=0$ for all $\mathbf{I}\in\mathcal{P}$, which implies that $\mathbf{I}$ and $\chi(\mathbf{I})$ share the same birth--death pair. Because $\mathcal{P}$ and $\mathcal{Q}$ are finite sets, for any $I\in\Delta^+$, the multiplicities of $I$ in $\mathcal{P}$ and $\mathcal{Q}$ are identical. Therefore, we conclude that $\mathcal{P}=\mathcal{Q}$.
\end{proof}

More general conditions on PDs, such as \emph{compactness} or \emph{local compactness}, under which the collection of PDs equipped with $d_B$ forms a metric space, can be found in~\cite{Structure_Stability_Persistence_Module}. The following observation concerning the behavior of $d_B$ on finite PDs sheds light on both the completeness properties and the inherent limitations of the bottleneck distance.

\begin{proposition}\label{Proposition: key observation}
Let $\mathcal{P}\in\widehat{\mathfrak{D}}$ be a finite PD, and let $\mathcal{Q}=\mathcal{P}\cup\{\mathbf{I}_1,\mathbf{I}_2,\ldots,\mathbf{I}_n\}$, where $\mathbf{I}_k\notin\mathcal{P}$ for all $k$, and the intervals $\mathbf{I}_k\in\Delta^{+}$ satisfy $\operatorname{cost}(\mathbf{I}_1)\leq \operatorname{cost}(\mathbf{I}_2)\leq \cdots \leq \operatorname{cost}(\mathbf{I}_n)$. If $\operatorname{cost}(\mathbf{I}_n)\leq \operatorname{cost}(\mathbf{I})$ for all $\mathbf{I}\in\mathcal{P}$, then $d_B(\mathcal{P},\mathcal{Q})=\operatorname{cost}(\mathbf{I}_n)=\operatorname{cost}(\omega)$, where $\omega:\mathcal{P}\hookrightarrow\mathcal{Q}$ denotes the canonical inclusion map.
\end{proposition}
\begin{proof}
Because both $\mathcal{P}$ and $\mathcal{Q}$ are finite, there exists a $\chi \in \mathbb{M}(\mathcal{P}, \mathcal{Q})$ such that $d_B(\mathcal{P},\mathcal{Q})=\operatorname{cost}(\chi)$. If all $\mathbf{I}_k$ are unmatched, then
\begin{equation*}
\operatorname{cost}(\mathbf{I}_n) \leq \operatorname{cost}(\chi).     
\end{equation*}
Otherwise, suppose $(\mathbf{J}, \mathbf{I}_k) \in \chi$ for some $\mathbf{J} \in \mathcal{P}$ and $k \in \{ 1, 2, \ldots, n \}$. Since $\mathcal{Q}=\mathcal{P}\cup\{\mathbf{I}_1,\mathbf{I}_2,\ldots,\mathbf{I}_n\}$ and $\mathcal{P}$ is finite, there exists $\mathbf{K}\in\mathcal{P}\subseteq\mathcal{Q}$ such that $(\mathbf{I},\mathbf{K})\notin\chi$ for all $\mathbf{I}\in\mathcal{P}$. In other words, $\mathbf{K}$ is unmatched in $\mathcal{Q}$ under $\chi$. This shows that $\operatorname{cost}(\chi) \geq \operatorname{cost}(\mathbf{K}) \geq \operatorname{cost}(\mathbf{I}_n)$.

On the other hand, the inclusion map $\omega: \mathcal{P} \hookrightarrow \mathcal{Q}$ is also a matching between $\mathcal{P}$ and $\mathcal{Q}$ such that $\mathrm{cost}(\mathbf{I},\omega(\mathbf{I})) = \mathrm{cost}(\mathbf{I}, \mathbf{I}) = 0$ for all $\mathbf{I}\in\mathcal{P}$. Because $\mathbf{I}_1,\mathbf{I}_2,\ldots,\mathbf{I}_n$ are all unmatched in $\mathcal{P} \sqcup \mathcal{Q}$ under $\omega$, we obtain $\operatorname{cost}(\omega) = \operatorname{cost}(\mathbf{I}_n)$. Hence,
\begin{equation*}
d_B(\mathcal{P},\mathcal{Q}) \leq \operatorname{cost}(\omega) = \operatorname{cost}(\mathbf{I}_n) \leq \operatorname{cost}(\chi) = d_B(\mathcal{P},\mathcal{Q}).
\end{equation*}
This implies that the values $d_B(\mathcal{P},\mathcal{Q})$, $\operatorname{cost}(\chi)$, and $\operatorname{cost}(\mathbf{I}_n)$ are identical.
\end{proof}

\begin{figure}
    \centering
    \includegraphics[width=\linewidth]{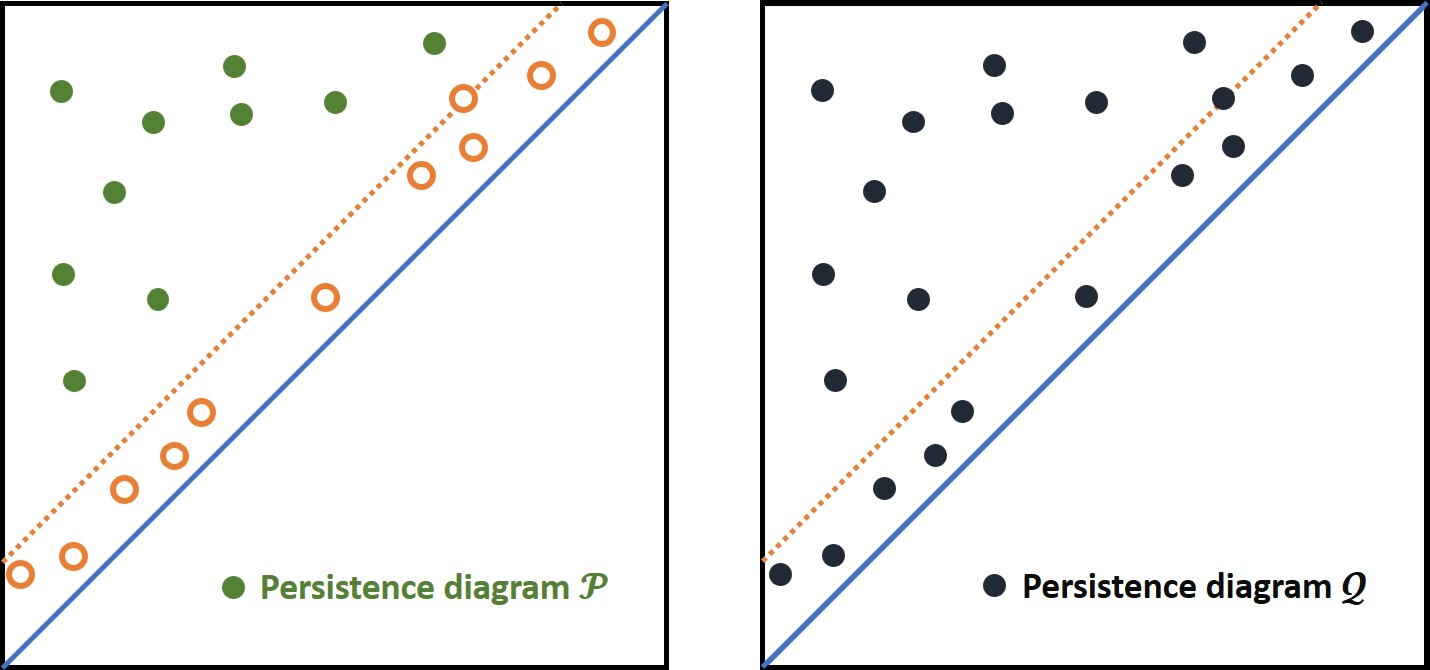}
    \caption{The left panel shows the original persistence diagram together with the newly added persistence intervals (open circles), while the right panel shows the resulting persistence diagram. The added intervals lie on or below the dashed line, whereas the original intervals lie above it.}
    \label{fig:example of proposition 1}
\end{figure}

Figure~\ref{fig:example of proposition 1} provides a geometric interpretation of Proposition~\ref{Proposition: key observation}. The persistence diagram $\mathcal{Q}$ is obtained from $\mathcal{P}$ by adding the persistence intervals represented by the open circles in the left panel. These additional intervals all lie between the diagonal and the dashed line, whereas every interval of $\mathcal{P}$ lies above the dashed line. Consequently, every newly added persistence interval has smaller cost than every interval already contained in $\mathcal{P}$.

Under the canonical inclusion map $\omega:\mathcal{P}\hookrightarrow\mathcal{Q}$, every interval of $\mathcal{P}$ is matched to itself, while the newly added persistence intervals remain unmatched. Since all unmatched intervals have relatively small costs, the largest unmatched cost is precisely $\operatorname{cost}(\mathbf{I}_n)$. Moreover, matching any newly added persistence interval with an interval of $\mathcal{P}$ would only increase the largest matching cost. Hence, the canonical inclusion map is already an optimal matching, and $d_B(\mathcal{P},\mathcal{Q}) = \operatorname{cost}(\mathbf{I}_n) = \operatorname{cost}(\omega)$. 

\section{Limitations of the bottleneck distance}

Although $d_B$ defines a metric on finite PDs, it still has limitations. We present two examples: the first shows that $(\widehat{\mathfrak{D}},d_B)$ is incomplete (see Example~\ref{Example: compleness analysis for bottleneck distance}), meaning that certain Cauchy sequences of PDs do not converge within this space, and the second is motivated by PDs arising from imaging data.

\subsection{The incompleteness of finite persistence diagrams}
We begin with an example illustrating that the metric space $(\widehat{\mathfrak{D}},d_B)$ is not complete. The sequence constructed below is Cauchy with respect to the bottleneck distance, but its limit cannot be represented by any finite PD.

\begin{example}\label{Example: compleness analysis for bottleneck distance}
For each $k\in\mathbb{N}$, let $\mathbf{I}_k=\bigl(\bigl(0,\tfrac{1}{k}\bigr),1\bigr)$, and consider the PD $\mathcal{P}_k=\{\mathbf{I}_1,\mathbf{I}_2,\ldots,\mathbf{I}_k\}$. Then, the sequence $\{ \mathcal{P}_k \}$ in the metric space $(\widehat{\mathfrak{D}}, d_B)$ is a Cauchy sequence. However, it does not converge to any element in $\widehat{\mathfrak{D}}$.    
\end{example}
\begin{proof}
For any $\epsilon>0$, choose $N\in\mathbb{N}$ such that $\frac{1}{N}<\epsilon$. By Proposition~\ref{Proposition: key observation}, for all $M,K\in\mathbb{N}$ with $N\leq M<K$, we have 
\begin{equation*}
d_B(\mathcal{P}_M,\mathcal{P}_K)= \operatorname{cost}(\mathbf{I}_{M+1}) = \frac{1}{2(M+1)}<\frac{1}{N}<\epsilon.    
\end{equation*}
This shows that $\{ \mathcal{P}_k \}$ is a Cauchy sequence in the metric space $(\widehat{\mathfrak{D}}, d_B)$.

Next, let $\mathcal{P}$ be an arbitrary element in $\widehat{\mathfrak{D}}$. Suppose that $\mathcal{P}$ contains $N$ elements for some $N\in\mathbb{N}_0$. Then, for any $M>N$ and any matching $\chi\in\mathbb{M}(\mathcal{P},\mathcal{P}_M)$, there must be at least $M-N$ unmatched elements in $\mathcal{P}_M$. In particular, if all elements $\mathbf{I}_1, \ldots, \mathbf{I}_N$ are matched, then $\operatorname{cost}(\chi) \geq \frac{1}{2(N+1)}$ since $\mathbf{I}_{N+1}$ is unmatched. Otherwise, $\operatorname{cost}(\chi) > \frac{1}{2(N+1)}$ if one of $\mathbf{I}_1, \ldots, \mathbf{I}_N$ is unmatched.  This shows that $d_B(\mathcal{P}, \mathcal{P}_M) \geq \frac{1}{2(N+1)}$ for all $M > N$, showing that $\{ \mathcal{P}_k \}$ does not converge to $\mathcal{P}$.
\end{proof}

\subsection{A limitation in imaging applications}
Persistence diagrams arising from imaging data often contain many short intervals caused by small local structures or image noise. The following example illustrates a limitation of the bottleneck distance in such situations: diagrams that differ only by collections of short intervals may have the same bottleneck distance.

\begin{example}\label{Example: the second limitation}
Let $\mathcal{P}\in\widehat{\mathfrak{D}}$ be a finite PD whose intervals have integer birth and death values. Set $\mathcal{P}_0=\mathcal{P}$. For each $k\in\mathbb{N}$, define $\mathcal{P}_k=\mathcal{P}_{k-1}\cup\{\mathbf{I}_k\}$, where $\mathbf{I}_k\notin\mathcal{P}_{k-1}$ has birth--death pair $(i_k,i_k+1)$ for some $i_k\in\mathbb{Z}$. Then, for all \(k\in\mathbb N\),
\begin{equation*}
d_B(\mathcal{P},\mathcal{P}_k) = \operatorname{cost}(\mathbf{I}_k) = \frac{1}{2}.
\end{equation*}
\end{example}
\begin{proof}
For every interval $\mathbf{I}$ with integer birth and death values, one has $\operatorname{cost}(\mathbf{I}) \geq \frac{1}{2} = \operatorname{cost}(\mathbf{I}_k)$ for all $k\in\mathbb{N}$. Since $\mathcal{P}$ is finite, the claim follows from Proposition~\ref{Proposition: key observation}.
\end{proof}

To provide a more geometric interpretation of Example~\ref{Example: the second limitation}, we use the toy examples in Figure~\ref{fig:filtrations_and_pds}. These examples illustrate how small modifications of digital images are reflected in their PDs and how such changes influence the bottleneck distance. The figure shows three filtrations of planar shapes formed by the closed squares corresponding to black pixels in $12\times12$ binary images. In each filtration, the first image is the original image, and the subsequent images are obtained by applying mathematical openings at increasing scales (see, e.g., \cite{chung2022multi}), resulting in progressively more black pixels. The filtrations in Figures~\ref{fig:filtrations_and_pds}(b) and (c) are obtained by adding a single isolated white pixel and several white pixels, respectively. At the level of PDs, these modifications are reflected by the PDs $\mathcal{P}$, $\mathcal{Q}$, and $\mathcal{R}$. Under the set representation of PDs, we have
\begin{equation*}
\mathcal{P}
=
\{((1,5),1),((2,5),1),((2,4),1),((2,4),2),((3,4),1),((3,4),2)\}.
\end{equation*}
Starting from $\mathcal{P}$, the PDs $\mathcal{Q}$ and $\mathcal{R}$ are obtained by adding persistence intervals of the form $\mathbf{I}_k=((1,2),k)$; that is,
\begin{equation*}
\mathcal{Q} = \mathcal{P} \cup \{ \mathbf{I}_1 \} \quad \text{and} \quad \mathcal{R} = \mathcal{P} \cup \{ \mathbf{I}_1, \mathbf{I}_2, \mathbf{I}_3, \mathbf{I}_4 \}.    
\end{equation*}

In this example, the multiplicities of the interval $(1,2)$ in PDs $\mathcal{Q}$ and $\mathcal{R}$ reflect the noise intensity of the original image. However, 
by the property shown in Example \ref{Example: the second limitation}, one obtains
\begin{equation*}
d_B(\mathcal{P}, \mathcal{Q}) = \frac{1}{2} = d_B(\mathcal{P}, \mathcal{R}). 
\end{equation*}

This example shows that the bottleneck distance cannot distinguish between the two noise intensities relative to the original PD $\mathcal{P}$. This limitation has also been observed in~\cite{SchniderWeberTDA24}, where it motivates the use of the \emph{Wasserstein distance}. Inspired by TDA-based image analysis \cite{kaczynski2004computational}, the present example provides a computational illustration in which persistence intervals of the form $(i,i+1)$ naturally correspond to image noise, while the bottleneck distance fails to capture its intensity.


\section{Conclusion}

The bottleneck distance is one of the fundamental metrics for comparing persistence diagrams in topological data analysis. In this exposition, we presented an elementary and self-contained introduction to its definition and basic properties, with an emphasis on making the ideas accessible and concrete. Through a series of examples, we also illustrated some limitations of the bottleneck distance, particularly in situations where persistence diagrams differ by collections of short intervals, a phenomenon that frequently arises in applications such as digital image analysis. We hope that this exposition provides a useful introduction to the metric geometry of persistence diagrams and serves as a starting point for further study in topological data analysis.

\section*{Acknowledgments}

This note was motivated by the TDA seminar of the student group in the Department of Mathematics at National Central University, supported by the Taiwan Society for Industrial and Applied Mathematics (TWSIAM). This work was supported by the National Science and Technology Council (NSTC) of Taiwan under Grant No.~NSTC~114-2811-M-008-069. We also thank GPT-5.2 for assistance with grammar checking and language editing.

\bibliographystyle{unsrt}
\bibliography{VancouverExamples}


\end{document}